\documentclass[11pt,a4paper,leqno]{amsart}

\usepackage[latin1]{inputenc}
\usepackage[T1]{fontenc}
\usepackage{amsfonts}
\usepackage{amsmath}
\usepackage{amssymb}
\usepackage{eurosym}
\usepackage{mathrsfs}
\usepackage{palatino}
\usepackage{color}
\usepackage{esint}
\usepackage{url}
\usepackage{verbatim}
\usepackage{graphicx}

\allowdisplaybreaks[4]

\usepackage{enumerate}

\usepackage[pagebackref,hypertexnames=false, colorlinks, citecolor=blue, linkcolor=blue, urlcolor=red]{hyperref}

\numberwithin{equation}{section}

\swapnumbers
\theoremstyle{plain}
\newtheorem{thm}[equation]{Theorem}
\newtheorem{lem}[equation]{Lemma}
\newtheorem{prop}[equation]{Proposition}
\newtheorem{cor}[equation]{Corollary}

\theoremstyle{definition}

\theoremstyle{remark}

\title{Variational Inequalities for Rough Bilinear Singular Integrals}

 \author{Yunan Zeng}

 \address[Y.Z.]{Center for Applied Mathematics, Tianjin University, Weijin Road 92, 300072 Tianjin, China}
 \email{zynn@tju.edu.cn}

\makeatletter
\@namedef{subjclassname@2020}{%
  \textup{2020} Mathematics Subject Classification}
\makeatother


\begin{document}

\allowdisplaybreaks

\begin{abstract}
We establish $q$-variational inequalities for bilinear homogeneous
singular integrals with mean-zero angular kernels
$\Omega\in L\log L(\mathbb S^{2n-1})$ for every $q>2$. Our estimates hold throughout the full Banach range
$1<r_1,r_2<\infty$ and $1\leq r<\infty$ with $1/r=1/r_1+1/r_2$.
The proof relies on a low- and high-frequency decomposition,
combined with vector-valued estimates for bilinear averages,
bilinear multiplier estimates, and an angular decomposition
of $\Omega$.
\end{abstract}

\maketitle
\section{Introduction}
Variational inequalities have been extensively studied in probability theory, ergodic theory, and harmonic analysis \cite{Lepingle1976,Bourgain1989,JSW2008,OSTTW2012}.
In particular, such inequalities have been established for truncations of the Hilbert transform \cite{CJRW2000}, higher-dimensional singular integrals \cite{CJRW2003},
rough singular integrals \cite{DHL2017}, and a class of nonconvolution Calder\'on--Zygmund operators \cite{CH2023}.

In the bilinear setting, Do, Muscalu, and Thiele \cite{DMT} proved variational estimates for paraproducts. Liu and Wang \cite{Liu2020} established variational inequalities for a class
of bilinear averages, and Ding, Hong, and Wu \cite{DHW2019} treated bilinear averages over convex bodies. More recently, Zeng and Fan \cite{ZF2026} established
variational estimates for the bilinear Hilbert transform.

In this paper, we study variational inequalities for the truncations of bilinear singular integrals of the form
$$T(f_1,f_2)(x)=\operatorname{p.v.}\iint_{\mathbb{R}^{2n}}K(x-y,x-z)f_1(y)f_2(z)dydz,$$
where
$$K(y,z):=\frac{\Omega\big((y,z)^\prime\big)}{|(y,z)|^{2n}},\quad \text{and}\quad(y,z)^\prime=\frac{(y,z)}{|(y,z)|},\quad |(y,z)|=(|y|^2+|z|^2)^{1/2}.$$
Here $\Omega\in L^1(\mathbb{S}^{2n-1})$  and $\Omega$ has mean zero on the sphere.
By the mean-zero condition on \(\Omega\), polar coordinates give
\begin{align*}
\iint_{\{\varepsilon\leq |(y,z)|\leq R\}}K(y,z)\,dy\,dz=\int_\varepsilon^R\frac{dr}{r}\int_{\mathbb S^{2n-1}}\Omega(\theta)\,d\sigma(\theta)=0
\end{align*}
for every \(0<\varepsilon\leq R<\infty\).
For $\varepsilon>0$, we define the truncated operator
$$T_\varepsilon(f_1,f_2)(x):=\int_{|(x-y,x-z)|>\varepsilon}K(x-y,x-z)f_1(y)f_2(z)dydz.$$
For $0<q<\infty$, we define the $q$-variation operator associated
with the family $\{T_\varepsilon\}_{\varepsilon>0}$ by
\[
V_q\bigl(T_\varepsilon(f_1,f_2):\varepsilon>0\bigr)(x):=
\sup_{\substack{N\ge1\\ \varepsilon_0>\cdots>\varepsilon_N>0}}
\Big(\sum_{j=0}^{N-1}\big|T_{\varepsilon_{j+1}}(f_1,f_2)(x)-T_{\varepsilon_j}(f_1,f_2)(x)\big|^q\Big)^{1/q}.
\]

The norm on the space $L\log L(\mathbb{S}^{2n-1})$ is defined as
\[
\|\Omega\|_{L\log L}:=\inf\bigg\{\lambda>0:\int_{\mathbb{S}^{2n-1}}\frac{|\Omega(w)|}{\lambda}\log \Big(e+\frac{|\Omega(w)|}{\lambda}\Big)d\sigma(w)\leq1\bigg\}.
\]
We shall prove the following theorem.
\begin{thm}\label{CCK}
Let $2<q<\infty,1<r_1,r_2<\infty, 1\leq r<\infty$, and
${1}/{r}={1}/{r_1}+{1}/{r_2}.$ 
Suppose that \(\Omega\in L\log L(\mathbb S^{2n-1})\) has mean zero on the sphere.
Then,  we have
\[
\|V_q(T_\varepsilon(f_1,f_2):\varepsilon>0)\|_{L^r(\mathbb{R}^n)}
\leq C_{n,q,r_1,r_2}\|\Omega\|_{L\log L(\mathbb{S}^{2n-1})}
\|f_1\|_{L^{r_1}(\mathbb{R}^n)}\|f_2\|_{L^{r_2}(\mathbb{R}^n)}.
\]
\end{thm}
The following two corollaries follow immediately from Theorem~\ref{CCK}.

\begin{cor}
Let $1<r_1,r_2<\infty, 1\leq r<\infty$ and $1/r=1/r_1+1/r_2$.
Suppose that $\Omega\in L\log L(\mathbb S^{2n-1})$ has mean zero on the sphere. Then 
\[
\|T(f_1,f_2)\|_{L^r(\mathbb R^n)}\le C_{n,r_1,r_2}\|\Omega\|_{L\log L(\mathbb S^{2n-1})} \|f_1\|_{L^{r_1}(\mathbb R^n)}\|f_2\|_{L^{r_2}(\mathbb R^n)}.
\]
\end{cor}
Grafakos, He, and Honz\'ik \cite{GHH2018} established $L^p$ bounds for bilinear rough singular integrals with
bounded angular kernels. In the range $r>1$, this corollary weakens the angular integrability
assumptions in earlier boundedness results \cite{HP,DPS}. Bhojak and Shrivastava \cite[Theorem~2.3]{BS2026} gave an
alternative proof of boundedness for the principal value operator
under an exponent-dependent $L(\log L)^A$ condition on $\Omega$. In dimension one, Dan and Xue \cite[Theorem~1.3]{DanXue2026}
obtained the corresponding $L\log L$ bound for the principal value operator. For $1/2<r<1$, the strong-type estimate fails in general,
even for mean-zero angular kernels in $L^s(\mathbb S^{2n-1})$ for some $s>1$ \cite[Proposition~3]{DS}. 
The above corollary thus completes the range of strong-type estimates for $T$ under the $L\log L$ assumption in arbitrary dimensions.

\begin{cor}\label{cor:maximal-truncation}
Let $1<r_1,r_2<\infty, 1\leq r< \infty$ and $1/r=1/r_1+1/r_2$.
Suppose that $\Omega\in L\log L(\mathbb S^{2n-1})$ has mean zero.
Define the maximal truncation by
\[
T^*(f_1,f_2)(x)=\sup_{\varepsilon>0}|T_\varepsilon(f_1,f_2)(x)|.
\]
Then, we have
\[
\|T^*(f_1,f_2)\|_{L^r(\mathbb R^n)}\le C_{n,r_1,r_2}\|\Omega\|_{L\log L(\mathbb S^{2n-1})}\|f_1\|_{L^{r_1}(\mathbb R^n)}\|f_2\|_{L^{r_2}(\mathbb R^n)}.
\]
\end{cor}
In the range $r>1$, this corollary extends the bilinear case of Park's strong-type estimate for the maximal truncation
\cite[Theorem~1]{ParkMaximal} from mean-zero angular kernels in $L^s(\mathbb S^{2n-1})$, $s>1$, to mean-zero angular kernels in
$L\log L(\mathbb S^{2n-1})$.

To prove Theorem~\ref{CCK}, we estimate the variation at dyadic truncation scales and the variation within each dyadic interval
separately. We define the corresponding long and short variations by
$$V^{L,q}(T(f_1,f_2))(x):=\sup_{k_1<\cdots<k_N,k_l\in\mathbb Z}\Big(\sum_{l=1}^{N-1}\big|T_{2^{k_{l+1}}}(f_1,f_2)(x)-T_{2^{k_{l}}}(f_1,f_2)(x)\big|^q\Big)^{1/q},$$
$$V^{S,q}(T(f_1,f_2))(x):=\Big(\sum_{j\in \mathbb{Z}} \sup_{2^j\leq u_1<\cdots<u_N\leq 2^{j+1}}\sum_{l=1}^{N-1}|T_{u_{l+1}}(f_1,f_2)(x)-T_{u_{l}}(f_1,f_2)(x)|^q\Big)^{1/q}.$$
The standard long--short variation decomposition gives
$$V_q\bigl(T_\varepsilon(f_1,f_2):\varepsilon>0\bigr)\lesssim V^{L,q}\bigl(T(f_1,f_2)\bigr)+V^{S,q}\bigl(T(f_1,f_2)\bigr).$$
It therefore suffices to establish the \(L^{r_1}\times L^{r_2}\to L^r\) boundedness of both the long and short variation operators.

Throughout the paper, we denote the Fourier transform of
$f$ by
\[
\mathcal{F}(f)(\xi):=\int_{\mathbb R^d}
f(x)e^{-2\pi i x\cdot\xi}\,dx.
\]
We first consider $f_1,f_2\in\mathcal B$, where
$$
\mathcal B:=\left\{f\in\mathcal S(\mathbb R^n):\operatorname{supp}\mathcal{F}(f) \text{ is compact and }0\notin\operatorname{supp}\mathcal{F}(f)\right\}.
$$
The class $\mathcal B$ is dense in $L^p(\mathbb R^n)$ for every $1<p<\infty$. The general case will be treated
by approximation.

In Section~\ref{section 2}, we establish the long variation estimate, while Section~\ref{section 3} is devoted to the short variation estimate. 
In both cases, we decompose the operator into low- and high-frequency parts and exploit the decay of the high-frequency contribution to the variation to obtain the desired estimates.
For the low-frequency part, the main difficulty is to avoid an additional logarithmic loss arising from the double summation over the input frequencies. 
For the high-frequency part, the challenge is to transfer the decay of the multipliers to the variation estimates, particularly at the endpoint $r=1$.
To overcome these difficulties, we combine vector-valued estimates and square function inequalities with two auxiliary variation estimates.

\section{The long variational estimate for theorem \ref{CCK}}\label{section 2}
The aim of this section is to prove the following theorem.
\begin{thm}\label{long varia}
	Let $2<q<\infty,1<r_1,r_2<\infty, 1\leq r<\infty$, and
${1}/{r}={1}/{r_1}+{1}/{r_2}.$ 
Suppose that \(\Omega\in L\log L(\mathbb S^{2n-1})\) has mean zero on the sphere.
Then,  we have
\[
\|V^{L,q}(T_\varepsilon(f_1,f_2):\varepsilon>0)\|_{L^r(\mathbb{R}^n)}
\leq C_{n,q,r_1,r_2}\|\Omega\|_{L\log L(\mathbb{S}^{2n-1})}
\|f_1\|_{L^{r_1}(\mathbb{R}^n)}\|f_2\|_{L^{r_2}(\mathbb{R}^n)}.
\]
\end{thm}
To prove Theorem~\ref{long varia}, we first express the differences between dyadic truncations as sums of integrals over dyadic annuli.
For $j\in\mathbb{Z}$, define
\[
A_j(f_1,f_2)=\iint_{\{2^j< (|x-y|^2+|x-z|^2)^{1/2}\leq 2^{j+1}\}}K(x-y,x-z)f_1(y)f_2(z)dydz.
\]
For simplicity of notation, set 
\[
K_j(x-y,x-z)=1_{\{2^j< (|x-y|^2+|x-z|^2)^{1/2}\leq 2^{j+1}\}}K(x-y,x-z).
\]
We begin with the following lemma, which allows us to reduce the $q$-variation estimate for partial sums of frequency-localized functions to a square function estimate.
\begin{lem}\label{lem 1}
Let $2<q<\infty$ and $0<c<C<\infty$. Suppose that
$(h_j)_{j\in\mathbb Z}$ is a sequence of functions on
$\mathbb R^n$ satisfying
\[
\operatorname{supp}\mathcal{F}(h_j)
\subset \{\xi\in\mathbb R^n:c2^{-j}\leq|\xi|\leq C2^{-j}\}
\]
for every $j\in\mathbb Z$. Then, for $1\leq s<\infty$, we have
\[
\Big\|\sup_{k_0<\cdots<k_N}\Big(\sum_{\nu=1}^{N}\big|\sum_{j=k_{\nu-1}}^{k_\nu-1}h_j\big|^q\Big)^{1/q}\Big\|_{L^s(\mathbb R^n)}\lesssim\Big\|\big(\sum_{j\in\mathbb Z}|h_j|^2\big)^{1/2}\Big\|_{L^s(\mathbb R^n)}.
\]
Here the supremum is taken over all finite increasing sequences
of integers, and the implicit constant depends only on
$n,s,q,c$ and $C$.
\end{lem}
\begin{proof}
	When $1<s<\infty$, the desired estimate follows directly from \cite[Theorem~1.1]{DMT}.

	When $s=1$, we choose a function $\psi\in\mathcal S(\mathbb R^n)$ such that its Fourier transform is supported in a slightly larger annulus and satisfies
\[
\mathcal{F}(\psi)(\xi)=1
\quad\text{for } c\leq|\xi|\leq C.
\]
Set $\psi_j(x)=2^{-nj}\psi(2^{-j}x)$. Let $\mathcal D$ denote the collection of all dyadic cubes in $\mathbb R^n$. For each $Q\in\mathcal D$ with $\ell(Q)=2^j$, define
$b_Q:=\sup_{y\in Q}|h_j(y)|$. We first claim that
\[
\Big\|\big(\sum_{Q\in \mathcal{D}}b_Q^21_Q(x)\big)^{1/2}\Big\|_{L^1}\lesssim \Big\|\big(\sum_{j\in\mathbb Z}|h_j|^2\big)^{1/2}\Big\|_{L^1}
\]
For any $N>2n$ and $x\in Q$, we have
\begin{align*}
    b_Q&=\sup_{y\in Q}|h_j*\psi_j(y)|\lesssim\sup_{y\in Q}\int_{\mathbb R^n} \frac{2^{-nj}|h_j(z)|}{(1+2^{-j}|y-z|)^N}dz\\
    &\lesssim\int_{\mathbb R^n}\frac{2^{-nj}|h_j(z)|}{(1+2^{-j}|x-z|)^N}dz\lesssim[M(|h_j|^{1/2})(x)]^2
\end{align*}
where the last inequality follows by writing \(|h_j(z)|=|h_j(z)|^{1/2}|h_j(z)|^{1/2}\), applying the estimate
\[
|h_j(z)|^{1/2}\lesssim (1+2^{-j}|x-z|)^{N/2}\left(\int_{\mathbb R^n}\frac{2^{-nj}|h_j(w)|}{(1+2^{-j}|x-w|)^N}\,dw\right)^{1/2},
\]
which follows from the rapid decay of \(\psi\), and using the fact that \(N/2>n\).
By the vector-valued maximal inequality, we obtain
\[
\Big\|\Big(\sum_{Q\in \mathcal{D}}b_Q^21_Q(x)\Big)^{1/2}\Big\|_{L^1}\lesssim \Big\|\Big(\sum_j\big[M(|h_j|^{1/2})\big]^4\Big)^{1/4}\Big\|_{L^2}^2\lesssim \Big\|\big(\sum_j|h_j|^2\big)^{1/2}\Big\|_{L^1}.
\]
We now proceed with a standard dyadic stopping-time argument. Define
\[
E_k:=\bigg\{x:\Big(\sum_{Q\in \mathcal{D}}b_Q^21_Q(x)\Big)^{1/2}>2^k\bigg\}
\]
and
\[
D_k:=\{Q\in\mathcal{D}:|Q\cap E_k|>|Q|/2,\,|Q\cap E_{k+1}|\leq |Q|/2 \}.
\]
Let $\mathcal F_k$ denote the collection of maximal dyadic cubes in $D_k$ with respect to inclusion. Then
\[
\sum_{I\in\mathcal F_k}|I|\leq 2\sum_{I\in\mathcal F_k}|I\cap E_k|\leq 2|E_k|.
\]
Set
\[
h_j^{k,I}(x):=\sum_{\substack{Q\in D_k,\ Q\subseteq I\\ \ell(Q)=2^j}}h_j(x)1_Q(x).
\]
We can thus decompose \(h_j\) as
\[
h_j=\sum_{k\in\mathbb Z}\sum_{I\in\mathcal F_k}h_j^{k,I}.
\]
Moreover, we have
\[
\sum_{j}\|h_j^{k,I}\|_{L^2}^2=\sum_{j}\sum_{\substack{Q\in D_k,\ Q\subseteq I\\ \ell(Q)=2^j}}\int_Q|h_j(x)|^2dx\leq2\sum_{Q\in D_k,Q\subseteq I}b_Q^2|Q\setminus E_{k+1}|\lesssim 2^{2(k+1)}|I|.
\]
We now claim that
\[
\Big\|\sup_{k_0<\ldots<k_N}\Big(\sum_{v=1}^{N}\big|\sum_{j=k_{v-1}}^{k_v-1}h_j^{k,I}*\psi_j\big|^q\Big)^{1/q}\Big\|_{L^1}\lesssim 2^k|I|.
\]
Then
\begin{align*}
	\Big\|\sup_{k_0<\cdots<k_N}\Big(\sum_{\nu=1}^{N}\big|\sum_{j=k_{\nu-1}}^{k_\nu-1}h_j\big|^q\Big)^{1/q}\Big\|_{L^1}\lesssim \sum_{k}\sum_{I\in \mathcal{F}_k}2^k|I|\lesssim \sum_k 2^k|E_k|\lesssim \Big\|\big(\sum_{j\in\mathbb Z}|h_j|^2\big)^{1/2}\Big\|_{L^1}.
\end{align*}
We now prove the claim. For the integral over $3I$, we have
	\[
\begin{aligned}
\int_{3I}\sup_{k_0<\cdots<k_N}&\Big(\sum_{\nu=1}^N\Big|\sum_{j=k_{\nu-1}}^{k_\nu-1}h_j^{k,I}*\psi_j(x)\Big|^q\Big)^{1/q}dx\\
&\lesssim |I|^{1/2}\Big\|\sup_{k_0<\cdots<k_N}\left(\sum_{\nu=1}^N\Big|\sum_{j=k_{\nu-1}}^{k_\nu-1}h_j^{k,I}*\psi_j\Big|^q\right)^{1/q}\Big\|_{L^2}\\
&\lesssim |I|^{1/2}\Big\|\Big(\sum_{j\in\mathbb Z}|h_j^{k,I}*\psi_j|^2\Big)^{1/2}\Big\|_{L^2}\\
&\lesssim |I|^{1/2}\Big(\sum_{j\in\mathbb Z}\|h_j^{k,I}\|_{L^2}^2\Big)^{1/2}\lesssim 2^k|I|
\end{aligned}
\]
where the second inequality follows from the case $s=2>1$. For the integral over \((3I)^c\), by the definition of \(h_j^{k,I}\), we have
\[
\operatorname{supp}h_j^{k,I}\subseteq I \quad\text{and}\quad h_j^{k,I}=0\quad\text{whenever }2^j>\ell(I).
\]
Consequently,
\begin{align*}
	\int_{(3I)^c}\sup_{k_0<\cdots<k_N}&\Big(\sum_{\nu=1}^N\Big|\sum_{j=k_{\nu-1}}^{k_\nu-1}h_j^{k,I}*\psi_j(x)\Big|^q\Big)^{1/q}dx\\
	&\leq \sum_{2^j\leq \ell(I)} \int_{(3I)^c}|h_j^{k,I}*\psi_j(x)|dx\lesssim  \sum_{2^j\leq \ell(I)} \frac{2^j}{\ell(I)}\|h^{k,I}_{j}\|_{L^1}\\
	&\leq |I|^{1/2} \sum_{2^j\leq \ell(I)} \frac{2^j}{\ell(I)}\|h^{k,I}_{j}\|_{L^2}\lesssim |I|^{1/2}\Big(\sum_{2^j\leq \ell(I)}\frac{2^{2j}}{\ell(I)^2}\Big)^{1/2}\Big(\sum_{j}\|h_j^{k,I}\|_{L^2}^2\Big)^{1/2}\\
	&\lesssim 2^k|I|
\end{align*}
The second inequality follows from Fubini's theorem and the rapid decay of \(\psi\), which yields
\[
\int_{(3I)^c}|\psi_j(x-y)|\,dx\lesssim \frac{2^j}{\ell(I)}\qquad\text{for all }y\in I
\]
and the third inequality follows from H\"older's inequality.

Combining the estimates over \(3I\) and \((3I)^c\) proves the claim.
\end{proof}
We next establish two auxiliary lemmas that will be used in the proof of Theorem~\ref{long varia}.

We first introduce the following notation. Choose a radial function \(\varphi\in\mathcal S(\mathbb R^n)\) such that
\[
\mathcal{F}(\varphi)(\xi)=1\quad\text{for }|\xi|\leq1,\qquad\mathcal{F}(\varphi)(\xi)=0\quad\text{for }|\xi|>2.
\]
For each \(l\in\mathbb Z\), define
\[
\varphi_l(x):=2^{-nl}\varphi(2^{-l}x),\qquad
P_lf:=\varphi_l*f,\qquad
\Delta_lf:=P_lf-P_{l+1}f.
\]
Then, we have
\[
f=\sum_{l\in\mathbb Z}\Delta_lf.
\]
Define
\[
\mathcal{A}_j(u,v)(x):=\int_{\mathbb{S}^{2n-1}}|\Omega(w)|\int_{1}^{2}|u(x-2^jtw_1)v(x-2^jtw_2)|\frac{dt}{t}d\sigma(w).
\]
It is easy to see that $\big|A_j(u,v)(x)\big|\leq \mathcal{A}_j(u,v)(x)$.
\begin{lem}\label{lem2}
Let \(\Omega\in L^1(\mathbb S^{2n-1})\), \(1<r_1,r_2<\infty\), and \(1\leq r<\infty\) satisfy \(1/r=1/r_1+1/r_2\). Then, for any two sequences of measurable functions \((u_j)_{j\in\mathbb Z}\) and \((v_j)_{j\in\mathbb Z}\) on \(\mathbb R^n\), we have
\begin{align}
	\Big\|\sum_j\mathcal{A}_j(u_j,v_j)\Big\|_{L^r}\lesssim \|\Omega\|_{L^1}\Big\|\big(\sum_j|u_j|^2\big)^{1/2}\Big\|_{L^{r_1}}\Big\|\big(\sum_j|v_j|^2\big)^{1/2}\Big\|_{L^{r_2}}.\label{eq1}
\end{align}	
Moreover, for any integer $b\geq0$, we have
\begin{align}
\Big\|\Big(\sum_j|\mathcal A_j(u_j,P_{j+b}f)|^2\Big)^{1/2}\Big\|_{L^r}\lesssim\|\Omega\|_{L^1}\Big\|\Big(\sum_j|u_j|^2\Big)^{1/2}\Big\|_{L^{r_1}}\|f\|_{L^{r_2}},\label{eq2}
\end{align}
where the implicit constant is independent of \(b\).
\end{lem}
\begin{proof}
	For $e\in \mathbb{R}^n$, define
	\[
	R_{j,e}h(x)=\int_{1}^{2}h(x-2^jte)\frac{dt}{t}.
	\]
	Let 
	\[
	M_ef(x)=\sup_{r>0}\frac{1}{2r}\int_{-r}^{r}|f(x+t\frac{e}{|e|})|dt\qquad e\neq 0.
	\]
	By a change of variables $s=2^jt$, we obtain 
	\[
	|R_{j,e}f(x)|\leq \int_{2^j}^{2^{j+1}}|f(x-se)|\frac{ds}{s}\leq 4M_ef(x),\quad\text{and}\quad R^*_{j,e}f(x)\leq 4 M_ef(x).
	\]
    Note that $R_{j,e}^*=R_{j,-e}$.
	For $e\ne0$, the one-dimensional maximal inequality and Fubini's theorem give the $L^s$ boundedness of $M_e$ for $1<s<\infty$,
    with a constant independent of $e$. For $e=0$, we have $M_0h=|h|$ and $R_{j,0}h=(\log 2)h$.
	
	We first prove (\ref{eq1}). When $r=1$, we make the change of variables $y=x-2^jtw_1$.
	\begin{align*}
		\sum_j\int_{\mathbb{R}^n}\int_{1}^{2}&|u_j(x-2^jtw_1)v_j(x-2^jtw_2)|\frac{dt}{t}dx\\
        =&\int_{\mathbb{R}^n}\sum_j|u_j(y)|R_{j,w_2-w_1}(|v_j|)(y)dy\\
		\lesssim &\int_{\mathbb{R}^n}\sum_j|u_j(y)|M_{w_2-w_1}v_j(y)dy\\
		\lesssim &\Big\|\Big(\sum_j\big|u_j\big|^2\Big)^{1/2}\Big\|_{L^{r_1}}\Big\|\Big(\sum_j\big|M_{w_2-w_1}v_j\big|^2\Big)^{1/2}\Big\|_{L^{r_2}}\\
		\lesssim &\Big\|\Big(\sum_j\big|u_j\big|^2\Big)^{1/2}\Big\|_{L^{r_1}}\Big\|\Big(\sum_j\big|v_j\big|^2\Big)^{1/2}\Big\|_{L^{r_2}}
	\end{align*}
  When $r>1$, we argue by duality. For $s>2$, we have
  \[
  \begin{aligned}
	  \Big\|\Big(\sum_j R_{j,e}\big(|\omega_j|^2\big)\Big)^{1/2}\Big\|_{L^s}^2&=\sup_{\substack{\|H\|_{L^{(s/2)^\prime}}\leq 1\\ H\geq 0}} \int_{\mathbb{R}^n}\sum_j R_{j,e}(|\omega_j|^2)Hdx\\
	  &=\sup_{H}\int_{\mathbb{R}^n}\sum_j |\omega_j|^2R^*_{j,e}Hdx\lesssim \Big\|\sum_j|\omega_j|^2\Big\|_{L^{s/2}}.
  \end{aligned}
  \]
Let $h$ be a nonnegative function in $L^{r'}(\mathbb R^n)$ with $\|h\|_{L^{r'}}=1$. Assume that $r_1\leq 2$, then $r_2,r^\prime>2$. For each fixed \(w\in\mathbb S^{2n-1}\),
\[
\begin{aligned}
	\sum_j\int_{\mathbb{R}^n}\int_{1}^{2}&|u_j(x-2^jtw_1)v_j(x-2^jtw_2)|h(x)\frac{dt}{t}dx\\
	\lesssim&\int_{\mathbb{R}^n}\Big(\sum_j|u_j(y)|^2\Big)^{1/2}\Big(\sum_{j}R_{j,w_2-w_1}\big(|v_j|^2\big)(y)\Big)^{1/2}\Big(\sup_j R_{j,-w_1}(h^2)(y)\Big)^{1/2}dy\\
	\lesssim&\Big\|\Big(\sum_j|u_j|^2\Big)^{1/2}\Big\|_{L^{r_1}}\Big\|\Big(\sum_{j}R_{j,w_2-w_1}\big(|v_j|^2\big)\Big)^{1/2}\Big\|_{L^{r_2}}\Big\|\Big(M_{-w_1}(h^2)\Big)^{1/2}\Big\|_{L^{r^\prime}}\\
	\lesssim &\Big\|\Big(\sum_j|u_j|^2\Big)^{1/2}\Big\|_{L^{r_1}}\Big\|\Big(\sum_j|v_j|^2\Big)^{1/2}\Big\|_{L^{r_2}}
\end{aligned}
\]
The case \(r_2\leq 2\) follows by symmetry. Finally, if \(r_1,r_2>2\), we apply the Cauchy-Schwarz inequality  to obtain
\begin{align*}
    \sum_j\int_{\mathbb{R}^n}\int_{1}^{2}&|u_j(x-2^jtw_1)v_j(x-2^jtw_2)|h(x)\frac{dt}{t}dx\\
    \leq &\int_{\mathbb{R}^n}\Big(\sum_j R_{j,w_1}(|u_j|^2)(x)\Big)^{1/2}
    \Big(\sum_j R_{j,w_2}(|v_j|^2)(x)\Big)^{1/2}h(x)dx\\
    \leq &\Big\|\Big(\sum_j R_{j,w_1}(|u_j|^2)\Big)^{1/2}\Big\|_{L^{r_1}}
    \Big\|\Big(\sum_j R_{j,w_2}(|v_j|^2)\Big)^{1/2}\Big\|_{L^{r_2}}\|h\|_{L^{r'}}\\
    \lesssim &\Big\|\Big(\sum_j|u_j|^2\Big)^{1/2}\Big\|_{L^{r_1}}\Big\|\Big(\sum_j|v_j|^2\Big)^{1/2}\Big\|_{L^{r_2}}.
\end{align*}
Integrating the above estimates against $|\Omega(w)|\,d\sigma(w)$ and using duality when $r>1$, we obtain \eqref{eq1}.
It remains to prove (\ref{eq2}). It is easy to see that for $b\geq0 $ and $t\in[1,2]$
\[
\mathcal{A}_j(u_j,P_{j+b}f)(x)\lesssim Mf(x)\int_{\mathbb{S}^{2n-1}}|\Omega(w)|M_{w_1}u_j(x)d\sigma(w).
\]
Thus, applying Minkowski's inequality and H\"older's inequality, we obtain
\begin{align*}
	\Big\|\Big(\sum_j\big|\mathcal{A}_j(u_j,P_{j+b}f)\big|^2\Big)^{1/2}\Big\|_{L^r}&\lesssim \int_{\mathbb{S}^{2n-1}}|\Omega(w)|\Big\|\Big(\sum_j\big|M_{w_1}u_j\big|^2\Big)^{1/2}\Big\|_{L^{r_1}}\|Mf\|_{L^{r_2}}d\sigma(w)\\
     &\lesssim \|\Omega\|_{L^1}\Big\|\Big(\sum_j|u_j|^2\Big)^{1/2}\Big\|_{L^{r_1}}\|f\|_{L^{r_2}}.
\end{align*}
This completes the proof.
\end{proof}
\begin{lem}\label{lem3}
    Let $1<s<\infty$ and $N\in\mathbb N$. Then, for every
    $f\in L^s(\mathbb R^n)$, we have
    \[
    \Big\|\Big(\sum_j\big|\sum_{a=-N}^{-1}\Delta_{j+a}f\big|^2\Big)^{1/2}\Big\|_{L^s}\lesssim_s (N+1)^{1/2}\|f\|_{L^s}.
    \]
\end{lem}
\begin{proof}
	We first consider the case $s=2$. By Plancherel's theorem, we have
	\begin{align*}
		 &\Big\|\Big(\sum_j\big|\sum_{a=-N}^{-1}\Delta_{j+a}f\big|^2\Big)^{1/2}\Big\|_{L^2}^2\\
		 &\quad=\int_{\mathbb{R}^n}\sum_j\big|\mathcal{F}(\varphi)(2^{j-N}\xi)-\mathcal{F}(\varphi)(2^j\xi)\big|^2|\mathcal{F}(f)(\xi)|^2d\xi\\
		 &\quad\lesssim(N+1)\|f\|_{L^2}^2
	\end{align*}
	where the last inequality follows from the fact that
\[
   \operatorname{supp}\Big(\mathcal{F}(\varphi)(2^{j-N}\cdot)-\mathcal{F}(\varphi)(2^j\cdot)\Big)\subseteq\{\xi\in\mathbb R^n:2^{-j}\leq|\xi|\leq2^{N+1-j}\},
\]
and hence, for each fixed $\xi\neq0$, there are at most $N+2$ nonzero terms in the sum over $j$.
Define the $\ell^2$-valued kernel
\[
K_N(x):=\big(\varphi_{j-N}(x)-\varphi_j(x)\big)_{j\in\mathbb Z}.
\]
By the triangle inequality and the rapid decay of $\varphi$ and its derivatives, we obtain
\[
\|K_N(x)\|_{\ell^2}\lesssim |x|^{-n},\quad  \|\nabla^k K_N(x)\|_{\ell^2}\lesssim |x|^{-n-k}.
\]
Set
\[
\mathcal U_Nf:=\frac{1}{(N+1)^{1/2}}\Big(\sum_{a=-N}^{-1}\Delta_{j+a}f\Big)_{j\in\mathbb Z}.
\]
We first restrict the index $j$ in $\mathcal U_N$ to $|j|\leq J$.
The first two conditions of the vector-valued Calder\'on--Zygmund
theorem \cite[Theorem~5.6.1]{249} follow readily from the preceding
estimates, while the third follows from the dominated convergence
theorem. Applying this theorem and then letting $J\to\infty$,
we obtain by the monotone convergence theorem
\[
\|\mathcal{U}_Nf\|_{L^s(\ell^2)}
\lesssim_s\|f\|_{L^s},\qquad 1<s<\infty,
\]
where the implicit constant is independent of $N$. This completes the proof.
\end{proof}
With the preceding lemmas at hand, we now decompose $A_j(f_1,f_2)$ into low- and high-frequency parts as follows.
\begin{align*}
	A_j(f_1,f_2)&=\sum_{a,b\in \mathbb{Z}}A_j(\Delta_{j+a}f_1,\Delta_{j+b}f_2)\\
	&=\sum_{a,b\geq -N}A_j(\Delta_{j+a}f_1,\Delta_{j+b}f_2)+\sum_{\min\{a,b\}<-N}A_j(\Delta_{j+a}f_1,\Delta_{j+b}f_2)\\
	&:=\mathcal{L}_{j,N}+\mathcal{H}_{j,N}.
\end{align*}
We shall estimate these two terms separately to obtain the desired conclusion of the theorem \ref{long varia}.
\begin{prop}\label{prop:low-frequency}
Let $2<q<\infty$, $1<r_1,r_2<\infty$, and $1\leq r<\infty$
satisfy $1/r=1/r_1+1/r_2$. Suppose that
$\Omega\in L^1(\mathbb S^{2n-1})$ has mean zero on the sphere.
Then, for every integer $N\geq4$, we have
\[
\Big\|\sup_{k_0<\cdots<k_M}\Big(\sum_{\nu=1}^M\Big|\sum_{j=k_{\nu-1}}^{k_\nu-1}\mathcal{L}_{j,N}\Big|^q\Big)^{1/q}
\Big\|_{L^r}\lesssim (N+1)\|\Omega\|_{L^1}\|f_1\|_{L^{r_1}}\|f_2\|_{L^{r_2}}.
\]
The implicit constant is independent of $N$.
\end{prop}
\begin{proof}
	Set
\[
U_{j,N}f:=P_{j-N}f-P_jf
=\sum_{a=-N}^{-1}\Delta_{j+a}f.
\]
By bilinearity, we decompose $\mathcal{L}_{j,N}$ into four terms as follows,
\begin{align*}
    \mathcal{L}_{j,N}
    &=A_j(P_{j-N}f_1,P_{j-N}f_2)\\
    &=A_j(P_jf_1,P_jf_2)+A_j(U_{j,N}f_1,P_jf_2)+A_j(P_jf_1,U_{j,N}f_2)+A_j(U_{j,N}f_1,U_{j,N}f_2)\\
    &=:\mathcal{L}_{j,N}^{1}+\mathcal{L}_{j,N}^{2}+\mathcal{L}_{j,N}^{3}+\mathcal{L}_{j,N}^{4}.
\end{align*}
For the first term, using the identity $P_jf=\sum_{a\geq0}\Delta_{j+a}f$, we further decompose
\begin{align*}
    \mathcal{L}_{j,N}^{1}
    &=A_j(P_jf_1,P_jf_2)=\sum_{a,b\geq0}A_j(\Delta_{j+a}f_1,\Delta_{j+b}f_2)\\
    &=\sum_{a\geq0}A_j(\Delta_{j+a}f_1,P_{j+a+4}f_2)
    +\sum_{a\geq0}A_j(P_{j+a+4}f_1,\Delta_{j+a}f_2)\\
    &\quad+\sum_{\substack{a,b\geq0\\|a-b|<4}}A_j(\Delta_{j+a}f_1,\Delta_{j+b}f_2):=\mathcal{L}_{j,N}^{1,1}+\mathcal{L}_{j,N}^{1,2}+\mathcal{L}_{j,N}^{1,3}.
\end{align*}

By symmetry, we need only consider $\mathcal{L}_{j,N}^{1,1}$ among the first two terms.

We claim that, for $a\geq0$ and $|y|,|z|\leq2^{j+1}$, we have
\[
|\Delta_{j+a}f_1(x-y)-\Delta_{j+a}f_1(x)|\lesssim 2^{-a}M(\Delta_{j+a}f_1)(x)
\]
and
\[
|P_{j+a+4}f_2(x-z)-P_{j+a+4}f_2(x)|\lesssim 2^{-a}M(P_{j+a+4}f_2)(x).
\]
To prove the claim, choose a radial function $\phi\in\mathcal{S}(\mathbb{R}^n)$ such that
\[
\mathcal{F}(\phi)(\xi)=1\quad\text{for }|\xi|\leq2.
\]
For each $l\in\mathbb Z$, define
\[
\phi_l(x):=2^{-nl}\phi(2^{-l}x).
\]
By the Fourier support properties of $\Delta_{j+a}f_1$ and $P_{j+a+4}f_2$, we have
\[
\Delta_{j+a}f_1=\phi_{j+a}*\Delta_{j+a}f_1,\qquad P_{j+a+4}f_2=\phi_{j+a}*P_{j+a+4}f_2.
\]
Let $g$ denote either $\Delta_{j+a}f_1$ or $P_{j+a+4}f_2$. Since $a\geq0$, for any $|h|\leq2^{j+1}$ and $t\in[0,1]$,
the rapid decay of $\nabla\phi$ gives
\begin{align*}
    |\nabla g(x-th)|\leq\int_{\mathbb R^n}|\nabla\phi_{j+a}(x-th-u)||g(u)|du\lesssim 2^{-j-a}Mg(x).
\end{align*}
The claim follows immediately from the mean value theorem. 
Consequently, by the mean-zero property of $\Omega$ and the above claim, for each fixed $a\geq0$, we obtain
\begin{align*}
    |A_j(\Delta_{j+a}f_1,P_{j+a+4}f_2)(x)|=&\Big|\iint_{\mathbb R^{2n}}K_j(y,z)\big[\Delta_{j+a}f_1(x-y)P_{j+a+4}f_2(x-z)\\
    &\qquad\qquad-\Delta_{j+a}f_1(x)P_{j+a+4}f_2(x)\big]dydz\Big|\\
    &\lesssim 2^{-a}\|\Omega\|_{L^1} M(\Delta_{j+a}f_1)(x)M(P_{j+a+4}f_2)(x).
\end{align*}
For each fixed $a\geq0$, let $H_j^a$ denote the Fourier transform
of $A_j(\Delta_{j+a}f_1,P_{j+a+4}f_2)$. To apply Lemma~\ref{lem 1},
we determine the support of $H_j^a$.
For any $\chi\in\mathcal S(\mathbb R^n)$, Fourier inversion
and Fubini's theorem yield
\begin{align*}
    \langle H_j^a,\chi\rangle&=\int_{\mathbb R^n} A_j(\Delta_{j+a}f_1,P_{j+a+4}f_2)(x) \mathcal{F}(\chi)(x)dx\\
    &=\iint_{\mathbb R^{2n}}m_j(\xi,\eta)\mathcal{F}\big(\Delta_{j+a}f_1\big)(\xi)\mathcal{F}\big(P_{j+a+4}f_2\big)(\eta)\int_{\mathbb R^n}e^{2\pi ix\cdot(\xi+\eta)}\mathcal{F}(\chi)(x)dx\,d\xi d\eta\\
    &=\iint_{\mathbb R^{2n}}m_j(\xi,\eta)\mathcal{F}\big(\Delta_{j+a}f_1\big)(\xi)\mathcal{F}\big(P_{j+a+4}f_2\big)(\eta)\chi(\xi+\eta)d\xi d\eta,
\end{align*}
where
\[
m_j(\xi,\eta)
=\iint_{\mathbb R^{2n}}K_j(y,z)
e^{-2\pi i(\xi\cdot y+\eta\cdot z)}dydz.
\]
Making the change of variables $\zeta=\xi+\eta$, we obtain
\begin{align*}
    \langle H_j^a,\chi\rangle
    =\int_{\mathbb R^n}\Big(
    \int_{\mathbb R^n}m_j(\xi,\zeta-\xi)
    \mathcal{F}\big(\Delta_{j+a}f_1\big)(\xi)
    \mathcal{F}\big(P_{j+a+4}f_2\big)(\zeta-\xi)d\xi
    \Big)\chi(\zeta)d\zeta.
\end{align*}
Thus, the identity
\[
H_j^a(\zeta)=\int_{\mathbb R^n}m_j(\xi,\zeta-\xi)\mathcal{F}\big(\Delta_{j+a}f_1\big)(\xi)\mathcal{F}\big(P_{j+a+4}f_2\big)(\zeta-\xi)d\xi
\]
holds in the sense of distributions. Since both sides are
continuous functions, the identity holds for every
$\zeta\in\mathbb R^n$.
The above computation shows that
\[
\operatorname{supp}H_j^a\subseteq\operatorname{supp}\mathcal{F}\big(\Delta_{j+a}f_1\big)+\operatorname{supp}\mathcal{F}\big(P_{j+a+4}f_2\big).
\]
By the definitions of $P_l$ and $\Delta_l$, we have
\[
\operatorname{supp}\mathcal{F}\big(\Delta_{j+a}f_1\big)\subseteq\left\{\xi\in\mathbb R^n:2^{-j-a-1}\leq|\xi|\leq2^{-j-a+1}\right\}
\]
and
\[
\operatorname{supp}\mathcal{F}\big(P_{j+a+4}f_2\big)\subseteq\left\{\eta\in\mathbb R^n:|\eta|\leq2^{-j-a-3}\right\}.
\]
Consequently,
\[
\operatorname{supp}H_j^a\subseteq\left\{\zeta\in\mathbb R^n:2^{-j-a-2}\leq|\zeta|\leq2^{-j-a+2}\right\}.
\]
Thus, after reindexing $l=j+a$, we may apply Lemma~\ref{lem 1} with a constant independent of $a$.
Combining the above estimates, we obtain
\begin{align*}
    &\Big\|\sup_{k_0<\cdots<k_M} \Big(\sum_{\nu=1}^M\Big|\sum_{j=k_{\nu-1}}^{k_\nu-1}\mathcal{L}_{j,N}^{1,1}\Big|^q\Big)^{1/q}\Big\|_{L^r}\\
    &\leq\sum_{a\geq0}\Big\|\sup_{k_0<\cdots<k_M}\Big(\sum_{\nu=1}^M \Big|\sum_{j=k_{\nu-1}}^{k_\nu-1}A_j(\Delta_{j+a}f_1,P_{j+a+4}f_2)\Big|^q\Big)^{1/q}\Big\|_{L^r}\\
    &\lesssim\sum_{a\geq0}\Big\|\Big(\sum_j|A_j(\Delta_{j+a}f_1,P_{j+a+4}f_2)|^2 \Big)^{1/2}\Big\|_{L^r}\\
    &\lesssim\|\Omega\|_{L^1}\sum_{a\geq0}2^{-a} \Big\|\Big(\sum_j|M(\Delta_{j+a}f_1)|^2\Big)^{1/2}\Big\|_{L^{r_1}} \Big\|\sup_j M(P_{j+a+4}f_2)\Big\|_{L^{r_2}}\\
    &\lesssim\|\Omega\|_{L^1}\sum_{a\geq0}2^{-a}\|f_1\|_{L^{r_1}}\|f_2\|_{L^{r_2}}\\
    &\lesssim\|\Omega\|_{L^1}\|f_1\|_{L^{r_1}}\|f_2\|_{L^{r_2}},
\end{align*}
where the penultimate inequality follows from the vector-valued
maximal inequality and the Littlewood--Paley inequality.

For $\mathcal{L}_{j,N}^{1,3}$, arguing as above and using the
mean-zero property of $\Omega$, we obtain, for $a,b\geq0$
with $|a-b|<4$,
\begin{align*}
    |A_j(\Delta_{j+a}f_1,\Delta_{j+b}f_2)(x)| &\lesssim (2^{-a}+2^{-b})\|\Omega\|_{L^1} M(\Delta_{j+a}f_1)(x)M(\Delta_{j+b}f_2)(x)\\
    &\lesssim 2^{-a}\|\Omega\|_{L^1} M(\Delta_{j+a}f_1)(x)M(\Delta_{j+b}f_2)(x).
\end{align*}
Bounding the variation directly by the $\ell^1$ norm and then
applying H\"older's inequality, we obtain
\begin{align*}
    &\Big\|\sup_{k_0<\cdots<k_M}\Big(\sum_{\nu=1}^M\Big|\sum_{j=k_{\nu-1}}^{k_\nu-1}\mathcal{L}_{j,N}^{1,3}\Big|^q\Big)^{1/q}\Big\|_{L^r}\leq\sum_{\substack{a,b\geq0\\|a-b|<4}} \Big\|\sum_j|A_j(\Delta_{j+a}f_1,\Delta_{j+b}f_2)|\Big\|_{L^r}\\
    &\lesssim\|\Omega\|_{L^1} \sum_{\substack{a,b\geq0\\|a-b|<4}}2^{-a}\Big\|\sum_j M(\Delta_{j+a}f_1)M(\Delta_{j+b}f_2) \Big\|_{L^r}\\
    &\leq\|\Omega\|_{L^1} \sum_{\substack{a,b\geq0\\|a-b|<4}}2^{-a} \Big\|\Big(\sum_j|M(\Delta_{j+a}f_1)|^2\Big)^{1/2}\Big\|_{L^{r_1}}\Big\|\Big(\sum_j|M(\Delta_{j+b}f_2)|^2 \Big)^{1/2}\Big\|_{L^{r_2}}\\
    &\lesssim\|\Omega\|_{L^1}\sum_{\substack{a,b\geq0\\|a-b|<4}}2^{-a}\|f_1\|_{L^{r_1}}\|f_2\|_{L^{r_2}}\lesssim\|\Omega\|_{L^1}\|f_1\|_{L^{r_1}}\|f_2\|_{L^{r_2}}.
\end{align*}
This completes the estimate for $\mathcal{L}_{j,N}^{1}$. We next turn to $\mathcal{L}_{j,N}^{2}$, as the estimate for
$\mathcal{L}_{j,N}^{3}$ follows by symmetry.
\[
\mathcal{L}_{j,N}^{2}=\sum_{a=-N}^{-4}A_j(\Delta_{j+a}f_1,P_jf_2)+\sum_{a=-1,-2,-3}A_j(\Delta_{j+a}f_1,P_jf_2).
\]
For the first sum, arguing as above and noting that
$2^{-j+1}\leq 2^{-j-a-3}$ for $-N\leq a\leq-4$, we obtain
\[
\operatorname{supp}\mathcal{F}\big(A_j(\Delta_{j+a}f_1,P_jf_2)\big)\subseteq\left\{\zeta\in\mathbb R^n:2^{-j-a-2}\leq|\zeta|\leq2^{-j-a+2}\right\}.
\]
Thus, applying Lemma~\ref{lem 1} after reindexing $l=j+a$, we obtain
\begin{align*}
    &\Big\|\sup_{k_0<\cdots<k_M}\Big(\sum_{\nu=1}^M\Big|\sum_{j=k_{\nu-1}}^{k_\nu-1}\sum_{a=-N}^{-4}A_j(\Delta_{j+a}f_1,P_jf_2)\Big|^q\Big)^{1/q}\Big\|_{L^r}\\
    &\leq\sum_{a=-N}^{-4}\Big\|\sup_{k_0<\cdots<k_M}\Big(\sum_{\nu=1}^M\Big| \sum_{j=k_{\nu-1}}^{k_\nu-1} A_j(\Delta_{j+a}f_1,P_jf_2)\Big|^q\Big)^{1/q}\Big\|_{L^r}\\
    &\lesssim\sum_{a=-N}^{-4}\Big\|\Big(\sum_j|A_j(\Delta_{j+a}f_1,P_jf_2)|^2 \Big)^{1/2}\Big\|_{L^r}\\
    &\lesssim\|\Omega\|_{L^1}\sum_{a=-N}^{-4}\Big\|\Big(\sum_j|\Delta_{j+a}f_1|^2 \Big)^{1/2}\Big\|_{L^{r_1}}\|f_2\|_{L^{r_2}}\\
    &\lesssim(N+1)\|\Omega\|_{L^1}\|f_1\|_{L^{r_1}}\|f_2\|_{L^{r_2}},
\end{align*}
where the last two inequalities follow from \eqref{eq2} in Lemma~\ref{lem2} with $b=0$ and the Littlewood--Paley inequality, respectively.

When $a=-1,-2,-3$, we further decompose
\begin{align*}
    A_j(\Delta_{j+a}f_1,P_jf_2)=A_j(\Delta_{j+a}f_1,P_{j+a+4}f_2)+\sum_{b=0}^{a+3} A_j(\Delta_{j+a}f_1,\Delta_{j+b}f_2).
\end{align*}
For the first term, arguing as above, we have
\[
\operatorname{supp}\mathcal{F}
\big(A_j(\Delta_{j+a}f_1,P_{j+a+4}f_2)\big)
\subseteq\left\{\zeta\in\mathbb R^n:
2^{-j-a-2}\leq|\zeta|\leq2^{-j-a+2}\right\}.
\]
For the first term, the same argument as in the case $a\leq-4$,
using Lemma~\ref{lem 1} and \eqref{eq2} in Lemma~\ref{lem2}
with $b=a+4$, yields the desired estimate.
For the second term, we bound the variation directly by the
$\ell^1$ norm and apply \eqref{eq1} in Lemma~\ref{lem2},
together with the Littlewood--Paley inequality.
Since there are only finitely many pairs $(a,b)$, we obtain
\[
\Big\|\sup_{k_0<\cdots<k_M}
\Big(\sum_{\nu=1}^M\Big|
\sum_{j=k_{\nu-1}}^{k_\nu-1}\sum_{a=-3}^{-1}
A_j(\Delta_{j+a}f_1,P_jf_2)
\Big|^q\Big)^{1/q}\Big\|_{L^r}
\lesssim\|\Omega\|_{L^1}
\|f_1\|_{L^{r_1}}\|f_2\|_{L^{r_2}}.
\]
This completes the estimate for $\mathcal{L}_{j,N}^{2}$.

Finally, for $\mathcal{L}_{j,N}^{4}$, bounding the variation
directly by the $\ell^1$ norm and applying \eqref{eq1} in
Lemma~\ref{lem2} and Lemma~\ref{lem3}, we obtain
\begin{align*}
    &\Big\|\sup_{k_0<\cdots<k_M}\Big(\sum_{\nu=1}^M\Big|\sum_{j=k_{\nu-1}}^{k_\nu-1}\mathcal{L}_{j,N}^{4}\Big|^q\Big)^{1/q}\Big\|_{L^r}\\
    &\leq\Big\|\sum_j\mathcal{A}_j(U_{j,N}f_1,U_{j,N}f_2)\Big\|_{L^r}\\
    &\lesssim\|\Omega\|_{L^1} \Big\|\Big(\sum_j|U_{j,N}f_1|^2\Big)^{1/2}\Big\|_{L^{r_1}}\Big\|\Big(\sum_j|U_{j,N}f_2|^2\Big)^{1/2}\Big\|_{L^{r_2}}\\
    &\lesssim(N+1)\|\Omega\|_{L^1}\|f_1\|_{L^{r_1}}\|f_2\|_{L^{r_2}}.
\end{align*}
Combining the estimates for $\mathcal{L}_{j,N}^{i}$,
$i=1,2,3,4$, completes the proof of the proposition.
\end{proof}
To estimate the high-frequency term $\mathcal{H}_{j,N}$, we shall
make use of the following bilinear multiplier theorem.
\begin{thm}[{\cite[Theorem~1.1]{GHS}}]\label{thmGK}
Let $1\leq q<4$ and set
$M_q':=\max\left\{2n,\left\lfloor\frac{2n}{4-q}\right\rfloor+1\right\}.$
Suppose that $m\in L^q(\mathbb R^{2n})\cap C^{M_q'}(\mathbb R^{2n})$
and that, for some $\delta>0$,
\[
|m(\xi,\eta)|\leq C'\min\bigl\{|(\xi,\eta)|,\,|(\xi,\eta)|^{-\delta}\bigr\},
\]
and
\[
|\partial^\alpha m(\xi,\eta)|\leq C_\alpha\min\bigl\{1,\,|(\xi,\eta)|^{-\delta}\bigr\}
\]
for all $(\xi,\eta)\neq(0,0)$ and all multi-indices
$\alpha\in\mathbb N_0^{2n}$ with $|\alpha|\leq M_q'$.
Let $\{r_k\}_{k\in\mathbb Z}$ be a sequence such that $|r_k|\leq1$ for every $k\in \mathbb{Z}$, and
define the bilinear multiplier operator
\begin{align*}
T(f,g)(x):=\iint_{\mathbb R^n\times\mathbb R^n}\Big(\sum_{k\in\mathbb Z}r_km(2^k\xi,2^k\eta)\Big)\mathcal{F}(f)(\xi)\mathcal{F}(g)(\eta)e^{2\pi i x\cdot(\xi+\eta)}\,d\xi\,d\eta.
\end{align*}
initially for $f,g\in\mathcal S(\mathbb R^n)$.
Then $T$ extends to a bounded bilinear operator from
$L^2(\mathbb R^n)\times L^2(\mathbb R^n)$ into $L^1(\mathbb R^n)$, with
\[
\|T(f,g)\|_{L^1(\mathbb R^n)}\leq C\|f\|_{L^2(\mathbb R^n)}\|g\|_{L^2(\mathbb R^n)},
\]
where $C$ depends only on $n,q,\delta,C'$, the constants $C_\alpha$
with $|\alpha|\leq M_q'$, and $\|m\|_{L^q(\mathbb R^{2n})}$,
and is independent of the sequence $\{r_k\}_{k\in\mathbb Z}$.
\end{thm}
\begin{prop}\label{prop:high-frequency}
Let $2<q<\infty$, $1<r_1,r_2<\infty$, and $1\leq r<\infty$
satisfy $1/r=1/r_1+1/r_2$. Suppose that
$\Omega\in L^\infty(\mathbb S^{2n-1})$ has mean zero on the sphere.
Then there exists a constant $\delta>0$ depending only on
$n,q,r_1$ and $r_2$ such that, for every integer $N\geq4$,
we have
\[
\Big\|\sup_{k_0<\cdots<k_M}
\Big(\sum_{\nu=1}^M\Big|
\sum_{j=k_{\nu-1}}^{k_\nu-1}\mathcal{H}_{j,N}
\Big|^q\Big)^{1/q}\Big\|_{L^r}
\lesssim 2^{-\delta N}\|\Omega\|_{L^\infty}
\|f_1\|_{L^{r_1}}\|f_2\|_{L^{r_2}}.
\]
The implicit constant is independent of $N$ and $\Omega$.
\end{prop}
\begin{proof}
    We first decompose $\mathcal{H}_{j,N}$ as follows.
\begin{align*}
    \mathcal{H}_{j,N}&=\sum_{\min\{a,b\}<-N}A_j(\Delta_{j+a}f_1,\Delta_{j+b}f_2)\\
    &=\sum_{a<-N}A_j(\Delta_{j+a}f_1,P_{j+a+4}f_2)+\sum_{a<-N}A_j(P_{j+a+4}f_1,\Delta_{j+a}f_2)\\
    &\quad+\sum_{\substack{\min\{a,b\}<-N\\|a-b|<4}}A_j(\Delta_{j+a}f_1,\Delta_{j+b}f_2):=\mathcal{H}_{j,N}^{1} +\mathcal{H}_{j,N}^{2} +\mathcal{H}_{j,N}^{3}.
\end{align*}
By symmetry, it suffices to consider $\mathcal{H}_{j,N}^{1}$ and $\mathcal{H}_{j,N}^{3}$.

We first estimate $A_j(\Delta_{j+a}f_1,P_{j+a+4}f_2)$.
To apply Theorem~\ref{thmGK}, we verify that the corresponding multiplier satisfies the hypotheses of the theorem.
Define $\zeta:=(\xi,\eta)\in \mathbb{R}^{2n}$ and $m_0(\zeta)=\mathcal{F}(K_0)(\zeta)$. For any multi-index \(\alpha\), we have
	\[
	\partial^{\alpha}m_0(\zeta)=(-2\pi i)^{|\alpha|}\int_{\mathbb{S}^{2n-1}}\Omega(w) w^{\alpha}\int_{1}^{2}t^{|\alpha|-1}e^{-2 \pi it\zeta \cdot w}dt d\sigma(w)	.
	\]
     Integration by parts gives
     \[
        \left|\int_1^2 t^{|\alpha|-1}e^{-2\pi it\zeta\cdot w}\,dt\right|\lesssim_\alpha \min\{1,|\zeta\cdot w|^{-1}\}.
     \]
	Assume $|\zeta|\geq1$, let $\theta=\zeta/|\zeta|$, then
	 \begin{align*}
			|\partial^{\alpha}m_0(\zeta)|\lesssim_{\alpha}&\|\Omega\|_{L^\infty}\int_{\mathbb{S}^{2n-1}}\min\{1,|\zeta|^{-1}| \theta\cdot w|^{-1}\} d\sigma(w)\\
			 \leq& \|\Omega\|_{L^\infty} \Big(\int_{|\theta\cdot w|<|\zeta|^{-1}}d\sigma(w)+|\zeta|^{-1}\int_{|\theta\cdot w|\geq |\zeta|^{-1}}| \theta\cdot w|^{-1} d\sigma(w)\Big),
	 \end{align*}
    where the first term satisfies
	\[
	\sigma\left\{w:|\theta\cdot w|<|\zeta|^{-1}\right\}\lesssim_n|\zeta|^{-1}
	\]
	and the second term satisfies
    \begin{align*}
        |\zeta|^{-1}\int_{\{|\theta\cdot w|\geq|\zeta|^{-1}\}}\frac{d\sigma(w)}{|\theta\cdot w|}&\leq\sum_{k=0}^{\lfloor\log_2|\zeta|\rfloor}2^{-k}\sigma\bigg\{w:\frac{2^k}{|\zeta|}\leq|\theta\cdot w|<\frac{2^{k+1}}{|\zeta|}\bigg\} \\
		&\lesssim\sum_{k=0}^{\lfloor\log_2|\zeta|\rfloor}2^{-k}\frac{2^{k+1}}{|\zeta|}\lesssim\frac{\log(e+|\zeta|)}{|\zeta|}.
     \end{align*}
    Now, we arrive at
	\[
	|\partial^{\alpha}m_0(\zeta)|\lesssim \|\Omega\|_{L^\infty}\frac{\log(e+|\zeta|)}{|\zeta|}\lesssim \|\Omega\|_{L^\infty} |\zeta|^{-1/2}.
	\] 
    For all $\zeta\in \mathbb{R}^{2n}$, $|\partial^\alpha m_0(\zeta)|\lesssim_{n,\alpha}\|\Omega\|_{L^\infty}(1+|\zeta|)^{-1/2}$. Next, define 
	\[
	m_a(\xi,\eta)=[\mathcal{F}(\varphi)(2^a\xi)-\mathcal{F}(\varphi)(2^{a+1}\xi)]\mathcal{F}(\varphi)(2^{a+4}\eta)m_0(\xi,\eta).
	\]
	Thus, the multiplier of $A_j(\Delta_{j+a}f_1,P_{j+a+4}f_2)$ is precisely $m_a(2^j\xi,2^j\eta)$ and 
	\[
	\operatorname{supp}m_a\subset \{(\xi,\eta):2^{-a-1}\leq |\xi|\leq 2^{-a+1},\quad |\eta|\leq 2^{-a-3}\}.
	\]
	The derivative estimates for $m_0$ and Leibniz's rule give, for derivatives up to any fixed finite order, we have $\|\partial^\alpha m_a\|_{L^\infty}\lesssim 2^{a/2}\|\Omega\|_{L^\infty}$.
	On the other hand, by Plancherel, we have $\|m_a\|_{L^2}\lesssim \|K_0\|_{L^2}\lesssim \|\Omega\|_{L^\infty}$. Combining the above estimates gives
	\[
	\|m_a\|_{L^3}\leq \|m_a\|_{L^\infty}^{1/3}\|m_a\|_{L^2}^{2/3}\lesssim 2^{a/6}\|\Omega\|_{L^\infty}.
	\]
	In order to use Theorem \ref{thmGK}, we define $\widetilde m_a:=2^{-a/6}\|\Omega\|_{L^\infty}^{-1}m_a$.  Since $\widetilde m_a$ is supported in the region where $1\leq|\zeta|\simeq 2^{-a},$
    the preceding estimates imply
   \[
     |\widetilde m_a(\zeta)|\lesssim_n\min\{|\zeta|,|\zeta|^{-1/3}\},
   \]
   and
   \[
     |\partial^\alpha\widetilde m_a(\zeta)|\lesssim_{n,\alpha}\min\{1,|\zeta|^{-1/3}\}.
   \]
   By Theorem \ref{thmGK} with $q=3,\delta=1/3,|\alpha|\leq 2n+1$, we obtain the following estimate uniformly over all sequences of signs $(\varepsilon_j)_j$
   \[
     \Big\|\sum_{j}\varepsilon_j A_j(\Delta_{j+a}f_1,P_{j+a+4}f_2)\Big\|_{L^1}\lesssim 2^{a/6}\|\Omega\|_{L^\infty}\|f_1\|_{L^2}\|f_2\|_{L^2}. 
   \]
   Finally, by Khintchine's inequality,
   \[
   \begin{aligned}
   \Big\|\big(\sum_{j}|A_j(\Delta_{j+a}f_1,P_{j+a+4}f_2)|^2\big)^{1/2}\Big\|_{L^1}\lesssim&\, \mathbb E\Big\|
   \sum_{j}\varepsilon_jA_j(\Delta_{j+a}f_1,P_{j+a+4}f_2)\Big\|_{L^1}\\
   \lesssim&2^{a/6}\|\Omega\|_\infty\|f_1\|_{L^2}\|f_2\|_{L^2}.
   \end{aligned}
   \]
   For $\min\{a,b\}<-N$ and $|a-b|<4$, choose a function $\rho\in C_c^\infty(\mathbb R^n)$ supported in
$\{\xi:1/4\leq|\xi|\leq4\}$ such that $\rho(\xi)=1$
for $1/2\leq|\xi|\leq2$. Define
\[
m_{a,b}(\xi,\eta):=\rho(2^a\xi)\rho(2^b\eta)m_0(\xi,\eta).
\]
Since $|\zeta|\simeq 2^{-a}\simeq 2^{-b}$ on the support
of $m_{a,b}$, arguing as above, we obtain
\[
\|\partial^\alpha m_{a,b}\|_{L^\infty}\lesssim_{n,\alpha}2^{a/2}\|\Omega\|_{L^\infty},\qquad\|m_{a,b}\|_{L^3}\lesssim 2^{a/6}\|\Omega\|_{L^\infty}.
\]
Thus, applying Theorem~\ref{thmGK} with $r_k=1_{\{j\}}(k)$ to the normalized multiplier as above, we obtain
\[
\|A_j(\Delta_{j+a}f_1,\Delta_{j+b}f_2)\|_{L^1}\lesssim 2^{a/6}\|\Omega\|_{L^\infty}\|\Delta_{j+a}f_1\|_{L^2}\|\Delta_{j+b}f_2\|_{L^2}.
\]
Summing over $j$ and applying the Cauchy--Schwarz inequality and the Littlewood--Paley inequality, we obtain
\begin{align*}
    \Big\|\sum_j|A_j(\Delta_{j+a}f_1,\Delta_{j+b}f_2)|\Big\|_{L^1}&\lesssim 2^{a/6}\|\Omega\|_{L^\infty} \sum_j\|\Delta_{j+a}f_1\|_{L^2}\|\Delta_{j+b}f_2\|_{L^2}\\
    &\lesssim 2^{a/6}\|\Omega\|_{L^\infty}\|f_1\|_{L^2}\|f_2\|_{L^2}.
\end{align*}
A direct computation yields
\begin{align*}
    |A_j(u,v)(x)| &\lesssim\|\Omega\|_{L^\infty}2^{-2nj}\int_{|y|\leq2^{j+1}}|u(x-y)|dy\int_{|z|\leq2^{j+1}}|v(x-z)|dz\\
    &\lesssim\|\Omega\|_{L^\infty}Mu(x)Mv(x).
\end{align*}
Consequently, for any $1<s_1,s_2<\infty$ and $1\leq s<\infty$ satisfying $1/s=1/s_1+1/s_2$, we have
\begin{align*}
    \Big\|\Big(\sum_j |A_j(\Delta_{j+a}f_1,P_{j+a+4}f_2)|^2\Big)^{1/2}\Big\|_{L^s} &\lesssim\|\Omega\|_{L^\infty}\|f_1\|_{L^{s_1}}\|f_2\|_{L^{s_2}},\\
    \Big\|\sum_j|A_j(\Delta_{j+a}f_1,\Delta_{j+b}f_2)|\Big\|_{L^s}&\lesssim\|\Omega\|_{L^\infty}\|f_1\|_{L^{s_1}}\|f_2\|_{L^{s_2}},
\end{align*}
uniformly in $a$ and $b$, where we have used the vector-valued maximal inequality and the Littlewood--Paley inequality.

Choose $0<\theta<\min\{1/r_1,1/r_2\}$ and set
\[
\frac1{s_i}=\frac{1/r_i-\theta/2}{1-\theta},\quad i=1,2,\qquad\frac1s=\frac{1/r-\theta}{1-\theta}.
\]
Then $1<s_1,s_2<\infty$ and $1\leq s<\infty$, with $s=1$ when $r=1$.

Applying \cite[Theorem~1.1]{GM} to the two sequence-valued
bilinear operators as constant analytic families, with
target couples $(L^s(\ell^u),L^1(\ell^u))$ for $u=2$ and
$u=1$, respectively, we obtain, with $\delta=\theta/6$,
\begin{align*}
    \Big\|\Big(\sum_j|A_j(\Delta_{j+a}f_1,P_{j+a+4}f_2)|^2\Big)^{1/2}\Big\|_{L^r}
    &\lesssim 2^{\delta a}\|\Omega\|_{L^\infty} \|f_1\|_{L^{r_1}}\|f_2\|_{L^{r_2}},\\ 
    \Big\|\sum_j |A_j(\Delta_{j+a}f_1,\Delta_{j+b}f_2)|\Big\|_{L^r}&\lesssim 2^{\delta a}\|\Omega\|_{L^\infty} \|f_1\|_{L^{r_1}}\|f_2\|_{L^{r_2}},
\end{align*}
where $\delta$ depends only on $n,r_1$ and $r_2$.

We now return to the estimate of $\mathcal{H}_{j,N}$. As in the treatment of $\mathcal{L}_{j,N}^{1,1}$, we have
\[
\operatorname{supp}\mathcal{F}\big(A_j(\Delta_{j+a}f_1,P_{j+a+4}f_2)\big)\subseteq\left\{\zeta\in\mathbb R^n:2^{-j-a-2}\leq|\zeta|\leq2^{-j-a+2}\right\}.
\]
Thus, applying Lemma~\ref{lem 1} after reindexing $l=j+a$ and using the preceding estimates, we obtain
\begin{align*}
    \Big\|\sup_{k_0<\cdots<k_M}&\Big(\sum_{\nu=1}^M\Big|\sum_{j=k_{\nu-1}}^{k_\nu-1}\mathcal{H}_{j,N}^{1}\Big|^q\Big)^{1/q}\Big\|_{L^r}\\
    &\lesssim\sum_{a<-N}\Big\|\Big(\sum_j|A_j(\Delta_{j+a}f_1,P_{j+a+4}f_2)|^2 \Big)^{1/2}\Big\|_{L^r}\\
    &\lesssim\|\Omega\|_{L^\infty} \sum_{a<-N}2^{\delta a}\|f_1\|_{L^{r_1}}\|f_2\|_{L^{r_2}}\\
    &\lesssim 2^{-\delta N}\|\Omega\|_{L^\infty}\|f_1\|_{L^{r_1}}\|f_2\|_{L^{r_2}}.
\end{align*}
By symmetry, the same estimate holds for
$\mathcal{H}_{j,N}^{2}$.

Finally, for $\mathcal{H}_{j,N}^{3}$, bounding the variation directly by the $\ell^1$ norm, we obtain
\begin{align*}
    &\Big\|\sup_{k_0<\cdots<k_M} \Big(\sum_{\nu=1}^M\Big|\sum_{j=k_{\nu-1}}^{k_\nu-1}\mathcal{H}_{j,N}^{3}\Big|^q\Big)^{1/q}\Big\|_{L^r}\\
    &\leq\sum_{\substack{\min\{a,b\}<-N\\|a-b|<4}}\Big\|\sum_j |A_j(\Delta_{j+a}f_1,\Delta_{j+b}f_2)|\Big\|_{L^r}\\
    &\lesssim\|\Omega\|_{L^\infty} \sum_{\substack{\min\{a,b\}<-N\\|a-b|<4}}2^{\delta a}\|f_1\|_{L^{r_1}}\|f_2\|_{L^{r_2}}\\
    &\lesssim 2^{-\delta N}\|\Omega\|_{L^\infty}\|f_1\|_{L^{r_1}}\|f_2\|_{L^{r_2}}.
\end{align*}
Combining the above estimates completes the proof of the proposition.
\end{proof}
Combining the two preceding propositions with an angular decomposition of $\Omega$, we obtain the desired long variation estimate.
\begin{proof}[Proof of Theorem~\ref{long varia}]
For any $\lambda>\|\Omega\|_{L\log L}$, define
\[
E_0:=\{|\Omega|\leq\lambda\},\qquad E_k:=\{2^{k-1}\lambda<|\Omega|\leq2^k\lambda\},\quad k>0,
\]
and
\[
\mu_k=\frac{1}{\lambda}\int_{E_k}|\Omega|d\sigma,\qquad\Omega_k=\Omega1_{E_k}-\frac{1}{\sigma(\mathbb S^{2n-1})}\int_{E_k}\Omega\,d\sigma.
\]
Thus, we obtain
\[
\Omega=\sum_{k\geq0}\Omega_k,\quad\|\Omega_k\|_{L^1}\leq2\lambda\mu_k,\quad\|\Omega_k\|_{L^\infty}\leq2^{k+1}\lambda.
\]
Moreover, each $\Omega_k$ has mean zero on the sphere.

Let $T_{\varepsilon,\Omega_k}$ denote the operator $T_\varepsilon$ with $\Omega$ replaced by $\Omega_k$.
For each $k\geq0$, choosing $N=\max\{4,\lceil2(k+1)/\delta\rceil\}$ and applying
Propositions~\ref{prop:low-frequency} and \ref{prop:high-frequency}, we arrive at
\begin{align*}
    &\|V^{L,q}(T_{\varepsilon,\Omega_k}(f_1,f_2): \varepsilon>0)\|_{L^r}\\
    &\lesssim\Big[(N+1)\|\Omega_k\|_{L^1}+2^{-\delta N}\|\Omega_k\|_{L^\infty}\Big]\|f_1\|_{L^{r_1}}\|f_2\|_{L^{r_2}}\\
    &\lesssim\lambda\Big[(k+1)\mu_k +2^{-2(k+1)}2^k\Big]\|f_1\|_{L^{r_1}}\|f_2\|_{L^{r_2}}\\
    &\lesssim\lambda\Big[(k+1)\mu_k+2^{-k}\Big]\|f_1\|_{L^{r_1}}\|f_2\|_{L^{r_2}}.
\end{align*}
Since a simple calculation gives
$\sum_{k\geq0}(k+1)\mu_k\lesssim1$, we obtain
\begin{align*}
    \sum_{k\geq0} \|V^{L,q}(T_{\varepsilon,\Omega_k}(f_1,f_2):\varepsilon>0)\|_{L^r}&\lesssim\lambda\sum_{k\geq0}\Big[(k+1)\mu_k+2^{-k}\Big]\|f_1\|_{L^{r_1}}\|f_2\|_{L^{r_2}}\\
    &\lesssim\lambda\|f_1\|_{L^{r_1}}\|f_2\|_{L^{r_2}}.
\end{align*}
For the partial sums $\sum_{k=0}^M\Omega_k$, the triangle inequality gives the desired bound uniformly in $M$.
Since $\sum_{k=0}^M\Omega_k$ converges to $\Omega$ in $L^1$, we first pass to the limit for finite $j$-sums and then
enlarge the finite index sets. Finally, letting $\lambda$ decrease to $\|\Omega\|_{L\log L}$ and using density, we obtain the desired estimate.
\end{proof}

\section{The short variational estimate for theorem \ref{CCK}}\label{section 3}
The aim of this section is to prove the following theorem. The main idea of the proof is very similar to that of the long variation estimate.
\begin{thm}\label{short varia}
	Let $2<q<\infty,1<r_1,r_2<\infty, 1\leq r<\infty$, and
${1}/{r}={1}/{r_1}+{1}/{r_2}.$ 
Suppose that \(\Omega\in L\log L(\mathbb S^{2n-1})\) has mean zero on the sphere.
Then,  we have
\[
\|V^{S,q}(T_\varepsilon(f_1,f_2):\varepsilon>0)\|_{L^r(\mathbb{R}^n)}
\leq C_{n,q,r_1,r_2}\|\Omega\|_{L\log L(\mathbb{S}^{2n-1})}
\|f_1\|_{L^{r_1}(\mathbb{R}^n)}\|f_2\|_{L^{r_2}(\mathbb{R}^n)}.
\]
\end{thm}
For $1\leq t\leq 2$, define
\[
T_{j,1,t}(f_1,f_2)(x):=\iint_{\{2^j<|(y,z)|\leq 2^{j}t\}}K(y,z)f_1(x-y)f_2(x-z)dydz.
\]
Then, a change of variables gives
$$V^{S,2}(T(f_1,f_2))= \Big(\sum_j V_2\big(T_{j,1,t}(f_1,f_2):t\in[1,2]\big)^2\Big)^{\frac{1}{2}}.$$
In the case of the short variation, the $\ell^2$ norm
over $j$ arises directly from the definition, so no
analogue of Lemma~\ref{lem 1} is needed. As in the treatment of the long variation, for each integer
$N\geq4$, we decompose $T_{j,1,t}(f_1,f_2)$ as follows.
\begin{align*}
    T_{j,1,t}(f_1,f_2)&=\sum_{a,b\in\mathbb Z}T_{j,1,t}(\Delta_{j+a}f_1,\Delta_{j+b}f_2)\\
    &=\sum_{a,b\geq-N}T_{j,1,t}(\Delta_{j+a}f_1,\Delta_{j+b}f_2)+\sum_{\min\{a,b\}<-N}T_{j,1,t}(\Delta_{j+a}f_1,\Delta_{j+b}f_2)\\
    &:=\mathcal{L}_{j,N,t}+\mathcal{H}_{j,N,t}.
\end{align*}
As in the treatment of the long variation, we first establish the following two propositions for $\mathcal{L}_{j,N,t}$ and $\mathcal{H}_{j,N,t}$, respectively. We then combine these
estimates with an angular decomposition of $\Omega$ to obtain theorem \ref{short varia}.
\begin{prop}\label{prop:short-low-frequency}
Let $1<r_1,r_2<\infty$ and $1\leq r<\infty$ satisfy
$1/r=1/r_1+1/r_2$. Suppose that
$\Omega\in L^1(\mathbb S^{2n-1})$ has mean zero on the sphere.
Then, for every integer $N\geq4$, we have
\[
\Big\|\Big(\sum_j V_2\big(\mathcal{L}_{j,N,t}:t\in[1,2]\big)^2\Big)^{1/2}\Big\|_{L^r}\lesssim (N+1)\|\Omega\|_{L^1}\|f_1\|_{L^{r_1}}\|f_2\|_{L^{r_2}}.
\]
The implicit constant is independent of $N$.
\end{prop}
\begin{proof}
    As in the treatment of the long variation, set
\[
U_{j,N}f:=P_{j-N}f-P_jf
=\sum_{a=-N}^{-1}\Delta_{j+a}f.
\]
By bilinearity, we decompose $\mathcal{L}_{j,N,t}$ into
four terms as follows.
\begin{align*}
    \mathcal{L}_{j,N,t} &=T_{j,1,t}(P_{j-N}f_1,P_{j-N}f_2)\\
    &=T_{j,1,t}(P_jf_1,P_jf_2)+T_{j,1,t}(U_{j,N}f_1,P_jf_2)\\
    &\quad+T_{j,1,t}(P_jf_1,U_{j,N}f_2)+T_{j,1,t}(U_{j,N}f_1,U_{j,N}f_2)\\
    &:=\mathcal{L}_{j,N,t}^{1} +\mathcal{L}_{j,N,t}^{2} +\mathcal{L}_{j,N,t}^{3} +\mathcal{L}_{j,N,t}^{4}.
\end{align*}
We first consider $\mathcal{L}_{j,N,t}^{1}$. Since the argument is similar to that in the proof of
Proposition~\ref{prop:low-frequency}, we only indicate the necessary modifications.

Passing to polar coordinates, we have
\[
T_{j,1,t}(u,v)(x)=\int_1^t\int_{\mathbb S^{2n-1}}\Omega(w)u(x-2^jsw_1)v(x-2^jsw_2)d\sigma(w)\frac{ds}{s}.
\]
Thus, differentiating with respect to $t$ and using the mean-zero property of $\Omega$, we obtain
\begin{align*}
   \partial_tT_{j,1,t}(u,v)(x)=\frac{1}{t}\int_{\mathbb S^{2n-1}}\Omega(w)\big[u(x-2^jtw_1)v(x-2^jtw_2)-u(x)v(x)\big]d\sigma(w).
\end{align*}
Consequently, by the fact that $V_2\leq V_1$, we have
\begin{align*}
    V_2\big(T_{j,1,t}(u,v):t\in[1,2]\big)(x)&\leq\int_1^2 \Big|\partial_tT_{j,1,t}(u,v)(x)\Big|dt\\
    &\leq\iint_{\mathbb R^{2n}}|K_j(y,z)||u(x-y)v(x-z)-u(x)v(x)|dydz.
\end{align*}
Therefore, using the same frequency decomposition and pointwise difference estimates as in the treatment of
$\mathcal{L}_{j,N}^{1}$, together with the vector-valued maximal inequality and the Littlewood--Paley inequality, we obtain
\[
\Big\|\Big(\sum_j V_2\big(\mathcal{L}_{j,N,t}^{1}:t\in[1,2]\big)^2\Big)^{1/2}\Big\|_{L^r}\lesssim\|\Omega\|_{L^1}\|f_1\|_{L^{r_1}}\|f_2\|_{L^{r_2}}.
\]
For $\mathcal{L}_{j,N,t}^{2}$ and $\mathcal{L}_{j,N,t}^{3}$,
by symmetry, it suffices to consider the former.
Observe that
\[
V_2\big(T_{j,1,t}(u,v):t\in[1,2]\big)(x)\leq\int_1^2|\partial_t T_{j,1,t}(u,v)(x)|dt\leq\mathcal{A}_j(u,v)(x).
\]
Thus, applying \eqref{eq2} in Lemma~\ref{lem2} with $b=0$
and Lemma \ref{lem3}, we obtain
\begin{align*}
    \Big\|\Big(\sum_j V_2\big(\mathcal{L}_{j,N,t}^{2}:t\in[1,2]\big)^2\Big)^{1/2}\Big\|_{L^r}&\leq\Big\|\Big(\sum_j|\mathcal{A}_j(U_{j,N}f_1,P_jf_2)|^2\Big)^{1/2}\Big\|_{L^r}\\
    &\lesssim\|\Omega\|_{L^1} \Big\|\Big(\sum_j|U_{j,N}f_1|^2 \Big)^{1/2}\Big\|_{L^{r_1}}\|f_2\|_{L^{r_2}}\\
    &\lesssim(N+1)^{1/2}\|\Omega\|_{L^1}\|f_1\|_{L^{r_1}}\|f_2\|_{L^{r_2}}.
\end{align*}
Finally, for $\mathcal{L}_{j,N,t}^{4}$, using the embedding
$\ell^1\subseteq\ell^2$ and applying \eqref{eq1} in
Lemma~\ref{lem2} and Lemma~\ref{lem3}, we obtain
\begin{align*}
    \Big\|\Big(\sum_j V_2\big(\mathcal{L}_{j,N,t}^{4}:t\in[1,2]\big)^2\Big)^{1/2}&\Big\|_{L^r}\leq\Big\|\sum_j\mathcal{A}_j (U_{j,N}f_1,U_{j,N}f_2)\Big\|_{L^r}\\
    &\lesssim\|\Omega\|_{L^1}\Big\|\Big(\sum_j|U_{j,N}f_1|^2\Big)^{1/2}\Big\|_{L^{r_1}} \Big\|\Big(\sum_j|U_{j,N}f_2|^2\Big)^{1/2}\Big\|_{L^{r_2}}\\
    &\lesssim(N+1)\|\Omega\|_{L^1}\|f_1\|_{L^{r_1}}\|f_2\|_{L^{r_2}}.
\end{align*}
Combining the above estimates completes the proof of the proposition.
\end{proof}
To estimate the high-frequency term, we first establish the following auxiliary lemma.
\begin{lem}\label{lem:short-variation}
Let $1<p<\infty$ and let $F$ be an absolutely continuous
function on $[1,2]$. Then
\[
V_2(F(t):t\in[1,2])\lesssim_p\Big(\int_1^2|F(t)|dt\Big)^{\frac{p-1}{2p-1}}\Big(\int_1^2|F'(t)|^pdt\Big)^{\frac{1}{2p-1}}.
\]
\end{lem}
\begin{proof}
Set $\alpha=1-1/p$. We first claim that, for any
$1\leq u<v\leq 2$,
\[
|F(v)-F(u)|^{1+\alpha}\lesssim \int_u^v |F(t)|^\alpha|F'(t)|dt.
\]
Indeed, set $d=|F(v)-F(u)|$. We may assume that $d>0$. By the triangle inequality, at least one of $|F(u)|$ and $|F(v)|$ is greater than or equal to $d/2$.
Without loss of generality, assume that $|F(u)|\geq d/2$. By continuity, there exists a first point $t_0\in(u,v)$ such that
\[
|F(t_0)-F(u)|=\frac{d}{4}.
\]
It follows that, for any $t\in[u,t_0]$,
\[
|F(t)|\geq |F(u)|-|F(t)-F(u)|\geq\frac{d}{4}.
\]
Consequently,
\begin{align*}
    \int_u^v |F(t)|^\alpha|F'(t)|dt &\geq \Big(\frac{d}{4}\Big)^\alpha\int_u^{t_0}|F'(t)|dt\geq \Big(\frac{d}{4}\Big)^\alpha|F(t_0)-F(u)|=\Big(\frac{d}{4}\Big)^{1+\alpha}.
\end{align*}
This proves the claim.

Since $1+\alpha<2$, for any partition
$1\leq t_0<t_1<\cdots<t_M\leq2$, applying the above
claim and H\"older's inequality, we obtain
\begin{align*}
    \Big(\sum_{\nu=1}^M  |F(t_\nu)-F(t_{\nu-1})|^2\Big)^{\frac{1+\alpha}{2}}&\leq\sum_{\nu=1}^M|F(t_\nu)-F(t_{\nu-1})|^{1+\alpha}\\
    &\lesssim\sum_{\nu=1}^M\int_{t_{\nu-1}}^{t_\nu}|F(t)|^\alpha|F'(t)|dt\\
    &\leq\int_1^2|F(t)|^\alpha|F'(t)|dt\\
    &\leq\Big(\int_1^2|F(t)|dt\Big)^\alpha\Big(\int_1^2|F'(t)|^pdt\Big)^{1/p}.
\end{align*}
Taking the supremum over all such partitions, we obtain
\[
V_2\big(F(t):t\in[1,2]\big)\lesssim_p\Big(\int_1^2|F(t)|dt\Big)^{\frac{p-1}{2p-1}}\Big(\int_1^2|F'(t)|^pdt\Big)^{\frac{1}{2p-1}}.
\]
This completes the proof.
\end{proof}
We now state the following decay estimate.
\begin{prop}\label{prop:short-high-frequency}
Let $1<r_1,r_2<\infty$, $1\leq r<\infty$ and $1/r=1/r_1+1/r_2$.
Suppose that $\Omega\in L^\infty(\mathbb S^{2n-1})$ has mean zero on the sphere.
Then there exists a constant $\delta>0$ depending only on
$n,r_1$ and $r_2$ such that, for any integer $N\geq4$,
\[
\Big\|\Big(\sum_jV_2(\mathcal{H}_{j,N,t}:t\in[1,2])^2\Big)^{1/2}\Big\|_{L^r}\lesssim 2^{-\delta N}\|\Omega\|_{L^\infty}\|f_1\|_{L^{r_1}}\|f_2\|_{L^{r_2}}.
\]
\end{prop}
\begin{proof}
As in the case of the long variation, we first decompose
$\mathcal H_{j,N,t}$ as follows.
\begin{align*}
    \mathcal H_{j,N,t} &=\sum_{a<-N}T_{j,1,t}(\Delta_{j+a}f_1,P_{j+a+4}f_2)+\sum_{a<-N}T_{j,1,t} (P_{j+a+4}f_1,\Delta_{j+a}f_2)\\
    &\quad+\sum_{\substack{\min\{a,b\}<-N\\|a-b|<4}} T_{j,1,t}(\Delta_{j+a}f_1,\Delta_{j+b}f_2):=\mathcal H_{j,N,t}^1 +\mathcal H_{j,N,t}^2 +\mathcal H_{j,N,t}^3.
\end{align*}
By symmetry, it suffices to consider $\mathcal H_{j,N,t}^1$ and $\mathcal H_{j,N,t}^3$.

We first estimate $\mathcal H_{j,N,t}^1$. Choose $1<p<\min\{2,r_1,r_2\}$.
For each fixed $a<-N$, applying Lemma~\ref{lem:short-variation}, followed by H\"older's
inequality twice and Minkowski's integral inequality, we obtain
\begin{align*}
    &\Big\|\Big(\sum_j V_2\big(T_{j,1,t}(\Delta_{j+a}f_1,P_{j+a+4}f_2):t\in[1,2]\big)^2 \Big)^{1/2}\Big\|_{L^r}\\
    &\lesssim\Bigg\|\Bigg(\sum_j\Big(\int_1^2|T_{j,1,t}(\Delta_{j+a}f_1,P_{j+a+4}f_2)|dt\Big)^{\frac{2(p-1)}{2p-1}}\\
    &\qquad\qquad\times\Big(\int_1^2|\partial_tT_{j,1,t}(\Delta_{j+a}f_1,P_{j+a+4}f_2)|^pdt\Big)^{\frac{2}{2p-1}} \Bigg)^{1/2}\Bigg\|_{L^r}\\
    &\leq \Big\|\Big(\sum_j\Big(\int_1^2|T_{j,1,t}(\Delta_{j+a}f_1,P_{j+a+4}f_2)|dt\Big)^2\Big)^{1/2}\Big\|_{L^r}^{\frac{p-1}{2p-1}}\\
    &\qquad\qquad\times\Big\|\Big(\sum_j\Big(\int_1^2|\partial_tT_{j,1,t}(\Delta_{j+a}f_1,P_{j+a+4}f_2)|^pdt \Big)^{2/p}\Big)^{1/2}\Big\|_{L^r}^{\frac{p}{2p-1}}\\
    &\leq\Big(\int_1^2\Big\|\Big(\sum_j|T_{j,1,t}(\Delta_{j+a}f_1,P_{j+a+4}f_2)|^2\Big)^{1/2}\Big\|_{L^r}dt\Big)^{\frac{p-1}{2p-1}}\\
    &\qquad\qquad\times\Big\|\Big(\sum_j\Big(\int_1^2|\partial_tT_{j,1,t}(\Delta_{j+a}f_1,P_{j+a+4}f_2)|^pdt\Big)^{2/p}\Big)^{1/2}\Big\|_{L^r}^{\frac{p}{2p-1}}.
\end{align*}
We now estimate the above two factors separately.

For the first factor, define
\[
m_{0,t}(\zeta):=
\int_{\mathbb S^{2n-1}}\Omega(w)
\int_1^t e^{-2\pi is\zeta\cdot w}\frac{ds}{s}d\sigma(w).
\]
Since
\[
\Big|\int_1^t s^{|\alpha|-1}
e^{-2\pi is\zeta\cdot w}ds\Big|
\lesssim_\alpha\min\{1,|\zeta\cdot w|^{-1}\}
\]
holds uniformly in $t\in[1,2]$, arguing as in the proof
of Proposition~\ref{prop:high-frequency}, we obtain
\[
|\partial^\alpha m_{0,t}(\zeta)|
\lesssim_{n,\alpha}
\|\Omega\|_{L^\infty}(1+|\zeta|)^{-1/2}.
\]
Moreover, by Plancherel's theorem, we have
\[
\|m_{0,t}\|_{L^2}\lesssim\|\Omega\|_{L^\infty}.
\]
The argument of Proposition~\ref{prop:high-frequency} now gives,
for some $\delta_0>0$,
\begin{align*}
    &\Big\|\Big(\sum_j|T_{j,1,t}(\Delta_{j+a}f_1,P_{j+a+4}f_2)|^2 \Big)^{1/2}\Big\|_{L^r}\lesssim 2^{a\delta_0}\|\Omega\|_{L^\infty} \|f_1\|_{L^{r_1}}\|f_2\|_{L^{r_2}},
\end{align*}
uniformly in $t\in[1,2]$.

For the second factor, using polar coordinates, we have
\[
\partial_tT_{j,1,t}(u,v)(x)=\frac1t\int_{\mathbb S^{2n-1}}\Omega(w)u(x-2^jtw_1)v(x-2^jtw_2)d\sigma(w).
\]
Thus, by H\"older's inequality and a change of variables, we obtain
\begin{align*}
    &\Big(\int_1^2|\partial_tT_{j,1,t}(u,v)(x)|^pdt\Big)^{1/p}\\
    &\lesssim\|\Omega\|_{L^\infty}\Big(\int_1^2\int_{\mathbb S^{2n-1}}|u(x-2^jtw_1)|^p |v(x-2^jtw_2)|^p d\sigma(w)dt\Big)^{1/p}\\
    &\lesssim\|\Omega\|_{L^\infty}\Big(2^{-2nj}\iint_{|(y,z)|\leq2^{j+1}}|u(x-y)|^p|v(x-z)|^pdy dz\Big)^{1/p}\\
    &\lesssim\|\Omega\|_{L^\infty}[M(|u|^p)(x)]^{1/p} [M(|v|^p)(x)]^{1/p}.
\end{align*}
Since $|P_{j+a+4}f_2(x)|\lesssim Mf_2(x)$,
applying H\"older's inequality, we obtain
\begin{align*}
    &\Big\|\Big(\sum_j\Big(\int_1^2|\partial_tT_{j,1,t}(\Delta_{j+a}f_1,P_{j+a+4}f_2)|^pdt \Big)^{2/p}\Big)^{1/2}\Big\|_{L^r}\\
    &\lesssim\|\Omega\|_{L^\infty}\Big\|\Big(\sum_j[M(|\Delta_{j+a}f_1|^p)]^{2/p}\Big)^{1/2}\Big\|_{L^{r_1}}\Big\|[M(|Mf_2|^p)]^{1/p}\Big\|_{L^{r_2}}\\
    &\lesssim\|\Omega\|_{L^\infty} \Big\|\Big(\sum_j|\Delta_{j+a}f_1|^2 \Big)^{1/2}\Big\|_{L^{r_1}} \|f_2\|_{L^{r_2}}\\
    &\lesssim\|\Omega\|_{L^\infty} \|f_1\|_{L^{r_1}}\|f_2\|_{L^{r_2}}.
\end{align*}
Combining the above estimates and setting
$\delta=\frac{p-1}{2p-1}\delta_0>0$, we obtain
\begin{align*}
    \Big\|\Big(\sum_jV_2\big(T_{j,1,t}(\Delta_{j+a}f_1,P_{j+a+4}f_2):t\in[1,2]\big)^2\Big)^{1/2}\Big\|_{L^r}\lesssim 2^{a\delta}\|\Omega\|_{L^\infty}\|f_1\|_{L^{r_1}}\|f_2\|_{L^{r_2}}.
\end{align*}
Summing over $a<-N$, we obtain
\begin{align*}
    \Big\|\Big(\sum_jV_2(\mathcal H_{j,N,t}^1:t\in[1,2])^2\Big)^{1/2}\Big\|_{L^r}&\lesssim\sum_{a<-N}2^{a\delta}\|\Omega\|_{L^\infty} \|f_1\|_{L^{r_1}}\|f_2\|_{L^{r_2}}\\
    &\lesssim 2^{-\delta N}\|\Omega\|_{L^\infty}\|f_1\|_{L^{r_1}}\|f_2\|_{L^{r_2}}.
\end{align*}

We now turn to $\mathcal H_{j,N,t}^3$. For $\min\{a,b\}<-N$ and $|a-b|<4$, since $|\Delta_{j+b}f_2(x)|\lesssim Mf_2(x)$,
the preceding estimate for the derivative remains valid with $P_{j+a+4}f_2$ replaced by $\Delta_{j+b}f_2$.
On the other hand, arguing as in the proof of Proposition~\ref{prop:high-frequency}, we have
\begin{align*}
    \Big\|\Big(\sum_j|T_{j,1,t}(\Delta_{j+a}f_1,\Delta_{j+b}f_2)|^2 \Big)^{1/2}\Big\|_{L^r}\lesssim 2^{a\delta_0}\|\Omega\|_{L^\infty}\|f_1\|_{L^{r_1}}\|f_2\|_{L^{r_2}},
\end{align*}
uniformly in $t\in[1,2]$.

Consequently, proceeding exactly as in the estimate
of $\mathcal H_{j,N,t}^1$, we obtain
\begin{align*}
    \Big\|\Big(\sum_jV_2\big(T_{j,1,t}(\Delta_{j+a}f_1,\Delta_{j+b}f_2):t\in[1,2]\big)^2\Big)^{1/2}\Big\|_{L^r}\lesssim 2^{a\delta}\|\Omega\|_{L^\infty}\|f_1\|_{L^{r_1}}\|f_2\|_{L^{r_2}}.
\end{align*}
Noting that
\[
\sum_{\substack{\min\{a,b\}<-N\\|a-b|<4}}2^{a\delta}\lesssim\sum_{a<-N+3}2^{a\delta}\lesssim 2^{-\delta N},
\]
we conclude that
\[
\Big\|\Big(\sum_jV_2(\mathcal H_{j,N,t}^3:t\in[1,2])^2\Big)^{1/2}\Big\|_{L^r}\lesssim 2^{-\delta N}\|\Omega\|_{L^\infty}\|f_1\|_{L^{r_1}}\|f_2\|_{L^{r_2}}.
\]
Combining the above estimates completes the proof.
\end{proof}
Combining Propositions~\ref{prop:short-low-frequency} and~\ref{prop:short-high-frequency} with the same angular
decomposition argument as in the proof of Theorem~\ref{long varia}, we obtain Theorem~\ref{short varia}.

Finally, Theorem~\ref{CCK} follows from Theorems~\ref{long varia} and~\ref{short varia}
and the long--short variation decomposition.

\section*{Acknowledgments}
I would like to express my sincere gratitude to my doctoral advisor,
Professor Kangwei Li, for his invaluable guidance and generous support throughout this research.

\section*{Declaration of AI use}
The main idea of this paper was conceived independently by the author.
The author used ChatGPT (OpenAI) to assist in extending this approach to the endpoint case, searching the literature, and checking
the proofs. The author takes full responsibility for the content of this paper.


\begin{thebibliography}{00}

\bibitem{BS2026}
A.~Bhojak and S.~Shrivastava,
An alternate approach to bilinear rough singular integrals,
preprint, arXiv:2508.19181v4, 2026.

\bibitem{Bourgain1989}
J.~Bourgain,
Pointwise ergodic theorems for arithmetic sets,
\textit{Publ. Math. Inst. Hautes \'Etudes Sci.}
\textbf{69} (1989), 5--41.

\bibitem{CJRW2000}
J.~T.~Campbell, R.~L.~Jones, K.~Reinhold, and M.~Wierdl,
Oscillation and variation for the Hilbert transform,
\textit{Duke Math. J.} \textbf{105} (2000), no.~1, 59--83.

\bibitem{CJRW2003}
J.~T.~Campbell, R.~L.~Jones, K.~Reinhold, and M.~Wierdl,
Oscillation and variation for singular integrals in higher dimensions,
\textit{Trans. Amer. Math. Soc.} \textbf{355} (2003), no.~5, 2115--2137.

\bibitem{CH2023}
Y.~Chen and G.~Hong,
The $L^2$-boundedness of the variational Calder\'on--Zygmund operators,
\textit{J. Geom. Anal.} \textbf{33} (2023), no.~2, Paper No.~73.

\bibitem{DanXue2026}
B.~Dan and Q.~Xue,
Endpoint criteria for one-dimensional bilinear rough singular integrals,
preprint, arXiv:2607.17207, 2026.

\bibitem{DHL2017}
Y.~Ding, G.~Hong, and H.~Liu,
Jump and variational inequalities for rough operators,
\textit{J. Fourier Anal. Appl.} \textbf{23} (2017), no.~3, 679--711.

\bibitem{DHW2019}
Y.~Ding, G.~Hong, and X.~Wu,
Variational inequalities for bilinear averaging operators over convex bodies,
preprint, arXiv:1912.09333, 2019.

\bibitem{DMT}
Y.~Do, C.~Muscalu, and C.~Thiele,
Variational estimates for paraproducts,
\textit{Rev. Mat. Iberoam.} \textbf{28} (2012), no.~3, 857--878.

\bibitem{DPS}
G.~Dosidis, B.~J.~Park, and L.~Slav\'ikov\'a,
Bilinear rough singular integrals near the critical integrability
via sharp Fourier multiplier criteria,
\textit{Trans. Amer. Math. Soc.},
doi: 10.1090/tran/9741.

\bibitem{DS}
G.~Dosidis and L.~Slav\'ikov\'a,
Multilinear singular integrals with homogeneous kernels near $L^1$,
\textit{Math. Ann.} \textbf{389} (2024), 2259--2271.

\bibitem{249}
L.~Grafakos,
\textit{Classical Fourier Analysis},
3rd ed., Graduate Texts in Mathematics, Vol.~249,
Springer, New York, 2014.

\bibitem{GHH2018}
L.~Grafakos, D.~He, and P.~Honz\'ik,
Rough bilinear singular integrals,
\textit{Adv. Math.} \textbf{326} (2018), 54--78.

\bibitem{GHS}
L.~Grafakos, D.~He, and L.~Slav\'ikov\'a,
$L^2\times L^2\to L^1$ boundedness criteria,
\textit{Math. Ann.} \textbf{376} (2020), nos.~1--2, 431--455.

\bibitem{GM}
L.~Grafakos and M.~Masty{\l}o,
Analytic families of multilinear operators,
\textit{Nonlinear Anal.} \textbf{107} (2014), 47--62.

\bibitem{HP}
D.~He and B.~J.~Park,
Improved estimates for bilinear rough singular integrals,
\textit{Math. Ann.} \textbf{386} (2023), 1951--1978.

\bibitem{JSW2008}
R.~L.~Jones, A.~Seeger, and J.~Wright,
Strong variational and jump inequalities in harmonic analysis,
\textit{Trans. Amer. Math. Soc.} \textbf{360} (2008), no.~12, 6711--6742.

\bibitem{Lepingle1976}
D.~L\'epingle,
La variation d'ordre $p$ des semi-martingales,
\textit{Z. Wahrscheinlichkeitstheorie Verw. Gebiete}
\textbf{36} (1976), 295--316.

\bibitem{Liu2020}
H.~Liu and H.~Wang,
Variational inequalities for bilinear averages,
\textit{Mathematika} \textbf{66} (2020), no.~3, 622--639.

\bibitem{OSTTW2012}
R.~Oberlin, A.~Seeger, T.~Tao, C.~Thiele, and J.~Wright,
A variation norm Carleson theorem,
\textit{J. Eur. Math. Soc.}
\textbf{14} (2012), no.~2, 421--464.

\bibitem{ParkMaximal}
B.~J.~Park,
Multilinear estimates for maximal rough singular integrals,
\textit{Ann. Sc. Norm. Super. Pisa Cl. Sci.},
published online in 2025, doi: 10.2422/2036-2145.202409\_020.

\bibitem{ZF2026}
Y.~Zeng and D.~Fan,
Variational estimates for the bilinear Hilbert transform,
preprint, arXiv:2611.20852, 2026.

\end{thebibliography}
\end{document}